\documentclass[11pt,a4paper,reqno]{amsart}
\usepackage{amsmath,amssymb,amsthm}
\usepackage[T1]{fontenc}
\usepackage{lmodern,microtype}
\usepackage{enumerate,needspace}
\usepackage[a4paper,textwidth=380pt,textheight=610pt,centering]{geometry}
\usepackage[hidelinks]{hyperref}
\hypersetup{
  pdftitle={On dilations of maximal orthogonal sets for the middle-fourth Cantor measure},
  pdfauthor={Yi-Qiu Mao and Zhi-Yi Wu},
  pdfkeywords={Middle-fourth Cantor measure, maximal orthogonal set, spectrum, spectral eigenvalue}
}
\numberwithin{equation}{section}
\allowdisplaybreaks[2]
\newcommand{\R}{\mathbb R}
\newcommand{\Z}{\mathbb Z}
\newcommand{\N}{\mathbb N}
\DeclareMathOperator{\spn}{span}
\newcommand{\SSp}{\mathcal S}
\newcommand{\ZZ}{\mathcal Z}
\newcommand{\dist}{\operatorname{dist}}
\makeatletter
\@namedef{subjclassname@2020}{\textup{2020} Mathematics Subject Classification}
\makeatother

\newtheorem{theorem}{Theorem}[section]
\newtheorem{proposition}[theorem]{Proposition}
\newtheorem{lemma}[theorem]{Lemma}
\newtheorem{corollary}[theorem]{Corollary}
\theoremstyle{remark}
\newtheorem{remark}[theorem]{Remark}
\newcommand{\LL}{\Lambda}
\newcommand{\GG}{\Gamma}
\newcommand{\eps}{\varepsilon}
\newcommand{\muh}{\widehat{\mu}_4}
\newcommand{\Sig}{\Sigma}
\newcommand{\OO}{\mathcal O}
\newcommand{\MM}{\mathcal M}
\title[Dilations of maximal orthogonal sets]
{On dilations of maximal orthogonal sets for the middle-fourth Cantor measure}
\author{Yi-Qiu Mao}
\address{Y.-Q. Mao, School of Mathematics and Information Science, Guangzhou~University,
 Guangzhou 510006, P.~R.~China}
\email{yqmao@gzhu.edu.cn}
\author{Zhi-Yi Wu}
\address{Z.-Y. Wu, School of Mathematics and Information Science, Guangzhou~University,
 Guangzhou 510006, P.~R.~China}
\email{zhiyi\_wu2021@163.com}
\begin{document}

\begin{abstract}
Let $\mu_4$ be the middle-fourth Cantor measure. For each odd
integer $K\geq3$ we construct a set $\GG$ of nonnegative integers
containing $0$ such that a real dilate $t\GG$ is maximal orthogonal
for $\mu_4$ exactly when $t$ is an odd integer, and is a spectrum
exactly when $t$ is an odd multiple of $K$. For each odd integer $r$
not divisible by $K$, the closed span of the exponentials with
frequencies in $r\GG$ has infinite codimension. The squared norms of
the projections of $e_{-4^\ell}$ onto these spans can be made to decay
at any prescribed rate, uniformly over prescribed growing finite ranges
of $r$. In particular, for $K=3$ we obtain a spectrum $\LL$ for which
$\LL/3$ is maximal orthogonal and incomplete. This supplements a result
of Dai [Math. Ann. \textbf{366} (2016), 1621--1647] and answers a
question of Dai, Fu and He [Sci. Sin. Math. \textbf{56} (2026),
1577--1602].
\end{abstract}
\maketitle

\section{Introduction and main results}

Let $\mu$ be a compactly supported Borel probability measure on $\R$.
For a countable set $\LL\subset\R$, write
\[
 e_\lambda(x)=e^{2\pi i\lambda x},\qquad
 E(\LL)=(e_\lambda)_{\lambda\in\LL}.
\]
We call $\LL$ an \emph{orthogonal set} of $\mu$ if the exponentials
in $E(\LL)$ are pairwise orthogonal in $L^2(\mu)$. An orthogonal set
$\LL$ is called \emph{maximal orthogonal} if for every $\alpha\notin\LL$
there exists a $\lambda\in\LL$ such that
$\langle e_\alpha,e_\lambda\rangle_{L^2(\mu)}\ne0$.
It is called \emph{incomplete} if the closed linear span of $E(\LL)$ is
a proper subspace of $L^2(\mu)$. If $E(\LL)$ is an orthonormal basis
of $L^2(\mu)$, we call $\LL$ a \emph{spectrum} of $\mu$ and $\mu$ a
\emph{spectral measure}.

For an integer $q\geq2$ and a real number $b>q$, let \(\mu_{q,b}\) be the \emph{Cantor measure} defined by
\begin{equation}\label{eq:measure-general}
 \mu_{q,b}=\frac{1}{q}\sum_{i=0}^{q-1}\mu_{q,b}\circ f_i^{-1},
 \qquad f_i(x)=\frac{x}{b}+\frac{i}{q},\quad i=0,1,\dots,q-1.
\end{equation}
It is a self-similar probability measure associated with the iterated function system \(\{f_i\}_{i=0}^{q-1}\). In the special case \(q=2\), the measure \(\mu_b:=\mu_{2,b}\) is called the \emph{Bernoulli convolution}. In particular, $\mu_4=\mu_{2,4}$ is the middle-fourth Cantor measure.

For every even integer $b\geq4$, Jorgensen and Pedersen \cite{JP}
showed that $\mu_b$ has the spectrum
\[
 \LL_b=\left\{\sum_{j=0}^{n-1}a_jb^j:
       a_j\in\{0,1\},\ n\geq1\right\}.
\]
Following a series of advances \cite{DJ07,HL08}, Dai~\cite{Dai12} finally resolved the spectrality problem for Bernoulli convolutions, proving that the only spectral Bernoulli convolutions are those with \(b=1/(2k)\) for \(k\ge 1\). Dai, He and Lau \cite{DHLau14}
extended this characterization to $\mu_{q,b}$, which is spectral if
and only if $b/q\in\Z$.

Even for a spectral measure, a maximal orthogonal set can be
incomplete. Dutkay, Han and Sun \cite{DHS} gave such an example for
$\mu_4$ and characterized its maximal orthogonal sets by labelings
of the binary tree. Related tree descriptions are available for
$\mu_{q,b}$ with $b/q\in\Z$ \cite{DHL} and for other self-similar
measures \cite{HTW}.

For a spectrum $\LL$ of $\mu$, the spectral eigenvalue problem asks
for which real numbers $t$ the dilate $t\LL$ is also a spectrum of
$\mu$. We refer to \cite{Dai,HTW,WangWu,WZ} and the references therein.
For $\mu_4$, Deng, Fu and Kang \cite[Theorems~1.2 and~4.9]{DFK}
constructed a single spectrum $\LL$ such that $r\LL$ is a spectrum
for every odd integer $r$. Lu \cite{Lu} studied sets of simultaneous
spectral eigenvalues for self-similar measures associated with
Hadamard triples.

A related question arises when one starts with a maximal orthogonal
set which is incomplete. Can an integral dilation of this set be a
spectrum? Dai \cite[Theorem 5.2]{Dai} proved, in the case of
\eqref{eq:measure-general} with $b>4$, that there exists a spectrum $\LL$ of
$\mu_b$ such that $\LL/(b-1)$ is maximal orthogonal and incomplete. Among these parameters, the only case left open by the restriction
$b>4$ is $(q,b)=(2,4)$. This remaining case
was later formulated as an open question by Dai, Fu and He at the end of
Section~4 of their survey \cite[p.~1588]{DFH}.

\medskip
\noindent\textbf{Question.} \emph{Does there exist an incomplete maximal
orthogonal set $\GG$ of $\mu_4$ such that $K\GG$ is a spectrum of
$\mu_4$ for some integer $K>1$?}
\medskip

We answer this question affirmatively for every odd integer $K>1$.
For each such $K$ we construct a single set $\GG$ for which we
determine both sets of real dilation factors
\begin{align*}
 \MM(\GG)&=\{t\in\R:t\GG\text{ is a maximal orthogonal set of }\mu_4\},\\
 \SSp(\GG)&=\{t\in\R:t\GG\text{ is a spectrum of }\mu_4\}.
\end{align*}
Throughout the paper, $\OO=2\Z+1$, $\N=\{1,2,\ldots\}$ and
$\N_0=\N\cup\{0\}$.

\begin{theorem}\label{thm:main}
Let $K\geq3$ be an odd integer. There exists a set
$0\in\GG\subset\N_0$ such that
\begin{equation}\label{eq:dilations}
 \MM(\GG)=\OO\qquad\text{and}\qquad \SSp(\GG)=K\OO.
\end{equation}
Moreover, for every odd integer $r$ not divisible by $K$, the closed
linear span of $E(r\GG)$ has infinite codimension in $L^2(\mu_4)$.
\end{theorem}

For example, when $K=9$, both $\GG$ and $3\GG$ are maximal orthogonal
and incomplete, whereas $9\GG$ is a spectrum. More generally, taking
$K=3^m$ with $m\geq1$ gives a set for which $m$ is the least
nonnegative integer $j$ such that $3^j\GG$ is a spectrum.

Taking $K=3$ supplements Dai's result \cite[Theorem~5.2]{Dai} to $b=4$.

\begin{corollary}\label{cor:dai}
There exists a spectrum $0\in\LL\subset3\N_0$ of $\mu_4$ such that
$\LL/3$ is an incomplete maximal orthogonal set for $\mu_4$.
\end{corollary}
\begin{proof}
Take $K=3$ in Theorem~\ref{thm:main} and put $\LL=3\GG$.
Then $3\in\SSp(\GG)$ and $1\in\MM(\GG)\setminus\SSp(\GG)$.
\end{proof}

\begin{corollary}\label{cor:integer}
Let $k\in\Z$. The measure $\mu_4$ admits a spectrum of the form
$kF$ with $F$ an incomplete maximal orthogonal set for $\mu_4$
if and only if $k$ is odd and $|k|>1$.
\end{corollary}
\begin{proof}
If $k$ is odd and $|k|>1$, take $K=|k|$ in Theorem~\ref{thm:main}.
Then $F=\GG$ has the required properties since $k\in K\OO$.

Conversely, suppose such an $F$ exists. Translating any frequency
set by $b\in\R$ multiplies all its exponentials by $e_b$. This
unitary map preserves orthogonality, maximality and completeness.
Taking $a\in F$ and replacing $F$ and $kF$ by $F-a$ and $kF-ka$,
respectively, we may assume that $0\in F$. By the zero set formula
\eqref{eq:zeros} below, $F\subset\Z$.
If $k$ is even, the frequency $1$ can be added to $kF\subset2\Z$
since all the differences are odd. Finally, complex conjugation
preserves completeness, so neither $F$ nor $-F$ is a spectrum.
\end{proof}

To prove Theorem~\ref{thm:main}, we construct a spectrum $\LL$
whose odd dilates are all spectra and set $\GG=\LL/K$.
The difficulty is that division by $K$ can destroy orthogonality. For example, the spectrum in
\cite[Theorem~4.9]{DFK} contains $0$ and $1$, and the frequencies
$0$ and $1/K$ fail to be orthogonal by \eqref{eq:zeros}.
To preserve maximal orthogonality under division, we impose
$\LL\subset K\Z$ by inserting the digit $2$ at
suitable levels of the binary tree. Along each continuation by zeros,
we can move the last such digit by multiples of an integer $B$ with
$4^B\equiv1\pmod K$ without changing the frequency modulo $K$.
Two branches ensure that $\gcd(\LL/K)=1$. The freedom to move
the last digit allows us to control the incompleteness of many
dilates simultaneously. Section~\ref{sec:main} gives a quantitative
form of Theorem~\ref{thm:main}. In Section~\ref{sec:dai} we give a
second proof of Corollary~\ref{cor:dai} using Dai's original construction.

\section{Preliminaries}\label{sec:prelim}

For a compactly supported Borel probability measure $\mu$ on $\R$
and a countable set $\Lambda\subset\R$, write
\[
 \widehat\mu(\xi)=\int_{\R} e^{-2\pi i\xi x}\,d\mu(x),
 \qquad Q_\Lambda^\mu(\xi)=\sum_{\lambda\in \Lambda}
             |\widehat\mu(\xi+\lambda)|^2.
\]
We recall the Jorgensen--Pedersen criterion for a set $\Lambda\subseteq\R$ \cite{JP}, which is a sufficient and necessary condition to decide whether $\Lambda$ is an orthogonal set or a spectrum of $\mu$.

\begin{lemma}\label{lem:JP}
For $\mu$ and $\Lambda$ as above, the following assertions hold.
\begin{enumerate}[(i)]
\item[\textup{(i)}] $\Lambda$ is an orthogonal set of $\mu$ if and only if
      $Q_\Lambda^\mu(\xi)\leq1$ for every $\xi\in\R$.
\item[\textup{(ii)}] $\Lambda$ is a spectrum of $\mu$ if and only if
      $Q_\Lambda^\mu(\xi)=1$ for every $\xi\in\R$.
\end{enumerate}
\end{lemma}

We now specialize to $\mu_4$ and abbreviate $Q_\Lambda^{\mu_4}$ to $Q_\Lambda$.
By \eqref{eq:measure-general} with $(q,b)=(2,4)$,
\[
 \muh(\xi)=\frac{1+e^{-\pi i\xi}}{2}\,\muh(\xi/4).
\]
Hence, writing $f(x)=\cos^2(\pi x/2)$, we have
\begin{equation}\label{eq:product}
 W(\xi):=|\muh(\xi)|^2=\prod_{j=0}^\infty f(4^{-j}\xi).
\end{equation}
Since $1-f(4^{-j}\xi)=O_\xi(4^{-2j})$ as $j\to\infty$,
the product vanishes precisely when one of its factors vanishes. Thus
\begin{equation}\label{eq:zeros}
 \ZZ(\muh)=\bigcup_{j=0}^\infty4^j\OO.
\end{equation}
In particular, a set $\Lambda$ is orthogonal if and only if
$(\Lambda-\Lambda)\setminus\{0\}\subset\ZZ(\muh)$.

\begin{lemma}\label{lem:division}
Let $K$ be an odd positive integer and let $\LL\subset K\Z$ be
orthogonal for $\mu_4$. Then $\LL/K$ is orthogonal. If $\LL$ is
maximal orthogonal, so is $\LL/K$.
\end{lemma}

\begin{proof}
If $4^ja\in K\Z$ with $a\in\OO$, then $K\mid a$ since $\gcd(K,4)=1$,
and $a/K$ is odd. Applying \eqref{eq:zeros} to the nonzero differences
in $\LL$ proves orthogonality of $\LL/K$.
If $x\notin\LL/K$ could be adjoined to $\LL/K$ while preserving
orthogonality, then $Kx\notin\LL$ could be adjoined to $\LL$,
since $K\ZZ(\muh)\subset\ZZ(\muh)$.
\end{proof}

For $\Lambda\subset\R$ countable, put
\[
 H_\Lambda=\overline{\spn E(\Lambda)}\subset L^2(\mu_4).
\]
For a closed subspace $H$ of $L^2(\mu_4)$, we write $P_H$ for the
orthogonal projection onto $H$ and $\dim H$ for its Hilbert space
dimension. Thus $\dim H_\Lambda^\perp$ is the codimension of $H_\Lambda$.
If $\Lambda$ is orthogonal, then
\begin{equation}\label{eq:projection}
 Q_\Lambda(\xi)=\|P_{H_\Lambda}e_{-\xi}\|^2,\qquad
 1-Q_\Lambda(\xi)=\|P_{H_\Lambda^\perp}e_{-\xi}\|^2,
\end{equation}
since $E(\Lambda)$ is an orthonormal basis of $H_\Lambda$.
The next estimate detects infinite codimension from the values of $Q_\Lambda$
on a single sequence.

\begin{lemma}\label{lem:dim}
Let $\Lambda$ be an orthogonal set of $\mu_4$. If $H_\Lambda^\perp$ is finite
dimensional, then
\[
 \sum_{\ell=0}^\infty\big(1-Q_\Lambda(4^\ell)\big)\leq \dim H_\Lambda^\perp.
\]
\end{lemma}
\begin{proof}
For $k>\ell\geq0$, the difference
$4^k-4^\ell=4^\ell(4^{k-\ell}-1)$ belongs to $4^\ell\OO$.
Hence $\{e_{-4^\ell}:\ell\in\N_0\}$ is orthonormal by \eqref{eq:zeros}.
Let $g_1,\dots,g_d$ be an orthonormal basis of $H_\Lambda^\perp$.
By \eqref{eq:projection} and Bessel's inequality,
\[
 \sum_{\ell=0}^\infty\big(1-Q_\Lambda(4^\ell)\big)
 =\sum_{j=1}^d\sum_{\ell=0}^\infty
 |\langle g_j,e_{-4^\ell}\rangle|^2\leq d. \qedhere
\]
\end{proof}

\subsection*{Tree mappings}
We use the notation of \cite{Dai,DHL,DHS}. Let $\Sig=\{0,1\}$.
Write $\Sig^*=\bigcup_{n\geq1}\Sig^n$ for the nonempty finite words
and $\Sig^\infty$ for the infinite words over $\Sig$.
For a finite or infinite word $I=i_1i_2\cdots$, denote by $I|_j$ its
prefix of length $j$. The length of a finite word $I$ is denoted by $|I|$.
We use $0^j$ and $0^\infty$ in the usual sense.

A mapping $\tau:\Sig^*\to\{-1,0,1,2\}$ is called a \emph{regular mapping}
if for every $n\geq1$ and $I=i_1\cdots i_n\in\Sig^n$,
\begin{enumerate}[(i)]
\item $\tau(0^n)=0$,
\item $\tau(I)\equiv i_n\pmod2$,
\item $\tau(I0^j)=0$ for all sufficiently large $j$.
\end{enumerate}
For such a mapping, let
\begin{equation}\label{eq:tree}
 P_\tau(I)=\sum_{j=1}^{|I|}\tau(I|_j)4^{j-1},\quad
 \lambda_\tau(I)=P_\tau(I)+\sum_{j=1}^\infty\tau(I0^j)4^{|I|+j-1}.
\end{equation}
The second sum has only finitely many nonzero terms.
Put $\mathcal I_n=\{i_1\cdots i_n\in\Sig^n:i_n=1\}$ and set
\[
 \LL(\tau)=\{0\}\cup\bigcup_{n\geq1}\{\lambda_\tau(I):I\in\mathcal I_n\}.
\]
Each eventually zero word is either $0^\infty$ or $I0^\infty$ for
a unique $I$ ending in $1$. Associate $0$ to the former and
$\lambda_\tau(I)$ to the latter. If two such words first differ at
position $k$, the corresponding frequencies differ by an element
of $4^{k-1}\OO$, since the labels at position $k$ have opposite
parity. Thus the representation is unique and $\LL(\tau)$ is
orthogonal by \eqref{eq:zeros}.

We give a direct proof of the following special case of Dai's criteria
\cite[Theorems~2.4, 2.6 and~5.1]{Dai}. The first assertion will
also be used separately in Section~\ref{sec:dai}.

\begin{lemma}\label{lem:common}
Suppose that $\tau$ is a regular mapping satisfying
\begin{equation}\label{eq:bounded}
 L:=\sup_{I\in\Sig^*}\#\{j\geq1:\tau(I0^j)\neq0\}<\infty .
\end{equation}
Then $\LL(\tau)$ is a spectrum of $\mu_4$. If, in addition, for each
$\omega\in\Sig^\infty$,
\begin{equation}\label{eq:periodic}
 \{\tau(\omega|_j)\}_{j\geq1}\ \text{is eventually periodic}
 \quad\Longrightarrow\quad
 \tau(\omega|_j)=0\ \text{for all large }j,
\end{equation}
then $s\LL(\tau)$ is a spectrum of $\mu_4$ for every $s\in\OO$.
\end{lemma}

\begin{proof}
Fix $\xi\in\R$ and $s\in\OO$. Starting at $z=\xi$, assign to
an edge with label $d$ the weight and the new state
\begin{equation}\label{eq:transition}
 p_d(z)=f(z+sd),\qquad z'=(z+sd)/4.
\end{equation}
Since the two outgoing labels have opposite parity and $s$ is odd,
the two weights sum to $1$. The products of these weights along
finite paths give consistent cylinder probabilities and hence a
probability measure $\mathbb P$ on $\Sig^\infty$. After reading
$I\in\Sig^m$ the state is $4^{-m}(\xi+sP_\tau(I))$.

Let $\omega$ be an eventually zero word and $\lambda$ its associated
frequency. Write $z_k$ for the state after $k$ steps, with $z_0=\xi$.
For every $k\geq1$,
\[
 \lambda-P_\tau(\omega|_k)\in4^k\Z,\qquad
 z_{k-1}+s\tau(\omega|_k)=4^{1-k}\big(\xi+sP_\tau(\omega|_k)\big).
\]
By the $2$-periodicity of $f$, the $k$th weight is
$f(4^{1-k}(\xi+s\lambda))$. Taking the limit of the probabilities of
the nested cylinders of $\omega$ gives $\mathbb P(\{\omega\})=W(\xi+s\lambda)$
by \eqref{eq:product}. Summing over the event $A$ of eventually zero
inputs yields
\begin{equation}\label{eq:path}
 \mathbb P(A)=Q_{s\LL(\tau)}(\xi).
\end{equation}

We need a uniform lower bound for the probability of the continuation
$0^\infty$ from a vertex with state in a nonempty compact set $C$ disjoint from
$\Z\setminus\{0\}$. Along this continuation all labels belong to
$\{0,2\}$, and at most $L$ of them are $2$. Since $f(u+2s)=f(u)$, a block of $h$ zero
labels followed by a $2$ has weight
\[
 \left(\prod_{j=0}^{h-1} f(4^{-j}z)\right) f(4^{-h}z+2s)
 =\prod_{j=0}^h f(4^{-j}z)\geq W(z).
\]
The state after the block lies in
\[
 T(C)=\left\{\frac{4^{-h}z+2s}{4}:z\in C,\quad
 h\in\N_0\right\}\cup \left\{\frac{s}{2}\right\},
\]
The set $T(C)$ is compact and contains no integer. Indeed, an
integer value for finite $h$ would give
$z\in4^h(4\Z-2s)\subset\Z\setminus\{0\}$, while the limiting state
$s/2$ is a half-integer. Iteration and \eqref{eq:zeros} give
\[
 \delta=\min\left\{W(u):u\in\bigcup_{i=0}^L T^i(C)\right\}>0,
 \qquad T^0(C)=C.
\]
The last infinite string of zero labels has weight $W$ at its
initial state. Thus the probability of $0^\infty$ from the given
vertex is at least $\delta^{L+1}$, uniformly in the vertex.

For $s=1$, the bound $|P_\tau(I)|\leq2(4^m-1)/3$ shows that all
states at sufficiently large depths lie in $C=[-3/4,3/4]$. This
proves the required uniform lower bound in this case without using
\eqref{eq:periodic}.

Now let $s\in\OO$ and assume \eqref{eq:periodic}. At sufficiently
large depths all states satisfy $|z|\leq M:=|s|+1$, and $[-M,M]$
is invariant under \eqref{eq:transition}. Take
\[
 C=\{z\in[-M,M]:\dist(z,\Z\setminus\{0\})\geq1/8\}.
\]
If $z\in[-M,M]\setminus C$, write $z=a+v$ with
$a\in\Z\setminus\{0\}$ and $|v|<1/8$. Of the two outgoing edges
choose the unique one whose label $d$ has the same parity as $a$.
Then $a+sd$ is even, and
\[
 p_d(z)=f(v),\qquad z'=\frac{a+sd}{4}+\frac v4.
\]
If $4\nmid a+sd$, then $a+sd\equiv2\pmod4$, so
\[
 \dist(z',\Z)\geq\frac12-\frac{|v|}{4}>\frac{15}{32}.
\]
In this case $z'\in C$. If $z'\notin C$, the new integer and error
are therefore $a'=(a+sd)/4\ne0$ and $v'=v/4$.

Suppose this procedure never reaches $C$. At every step the
congruence $a+sd\equiv0\pmod4$ determines $d$ uniquely among
$\{-1,0,1,2\}$, since $s$ is odd. Thus $a$ determines $a'$ as
well. The bounded integers $a$ take only finitely many values, so
the labels would be eventually periodic. By \eqref{eq:periodic}
they would eventually vanish. The recursion would then force a
nonzero integer to be divisible by every power of $4$, a contradiction.
If the chosen path first reaches $C$ after $h$ steps, its weight is
\[
 \prod_{j=0}^{h-1}f(4^{-j}v)\geq W(v)\geq
 \min_{|u|\leq1/8}W(u)>0.
\]
This lower bound is independent of $h$.

Let $\mathcal F_m$ be the $\sigma$-algebra generated by the first
$m$ symbols. In both cases, reaching $C$ and then reading only zeros
gives a continuation in $A$. The two lower bounds therefore yield
$\mathbb P(A\mid\mathcal F_m)\geq c>0$ almost surely for all
sufficiently large $m$, with $c$ independent of the prefix and $m$.
Since $A\in\sigma(\bigcup_m\mathcal F_m)$, the martingale
convergence theorem gives
$\mathbb P(A\mid\mathcal F_m)\to\mathbf{1}_A$ almost surely.
Hence $\mathbb P(A)=1$. By \eqref{eq:path},
$Q_{s\LL(\tau)}(\xi)=1$ for every $\xi\in\R$, and
Lemma~\ref{lem:JP}\textup{(ii)} proves the assertion.
\end{proof}

\section{Proof of Theorem~\ref{thm:main}}\label{sec:main}

We prove the following quantitative form of the theorem.

\begin{proposition}\label{prop:quantitative}
Let $K\geq3$ be an odd integer. Given sequences
$0<\eps_\ell\downarrow0$ and $1\leq R_\ell\uparrow\infty$ indexed
by $\ell\in\N_0$, there exists a set $0\in\GG\subset\N_0$
satisfying \eqref{eq:dilations} and
\begin{equation}\label{eq:rate}
 Q_{r\GG}(4^\ell)\leq\eps_\ell
 \quad\text{whenever }\ell\in\N_0,\quad r\in\OO,\quad
 K\nmid r,\quad |r|\leq R_\ell.
\end{equation}
\end{proposition}

\begin{proof}[Proof of Theorem~\ref{thm:main} assuming Proposition~\ref{prop:quantitative}]
Choose any two sequences as in the proposition and let $\GG$ be
the resulting set. Fix $r\in\OO$ with $K\nmid r$. Since
$|r|\leq R_\ell$ for all sufficiently large $\ell$,
\eqref{eq:rate} gives $Q_{r\GG}(4^\ell)\to0$. Consequently
\[
 \sum_{\ell=0}^\infty\big(1-Q_{r\GG}(4^\ell)\big)=\infty.
\]
By \eqref{eq:dilations}, $r\GG$ is orthogonal. Lemma~\ref{lem:dim}
now yields $\dim H_{r\GG}^\perp=\infty$.
\end{proof}

We prove Proposition~\ref{prop:quantitative} in three steps.
First we impose divisibility by $K$ on the tree frequencies.
We then determine the maximal orthogonal dilates. Finally we choose
the remaining free parameters to obtain \eqref{eq:rate}.

\subsection{Construction of the tree mapping}
Fix an odd integer $K\geq3$. Since $\gcd(4,K)=1$, the multiplicative
order $B$ of $4$ modulo $K$ is well defined. Put
\begin{equation}\label{eq:order}
 D:=4^B\equiv1\pmod K.
\end{equation}
Let $\{m_n\}_{n\geq1}$ be a sequence of positive integers to be specified
later. We first construct a regular mapping $\tau$ for any such sequence.

Set $\tau(0^j)=0$ for $j\geq1$. For $I\in\mathcal I_n$, put
\begin{equation}\label{eq:sign}
 \tau(I)=\sigma_n=(-1)^h\qquad\text{if }2^h\leq n<2^{h+1}.
\end{equation}
Here we use a variant of the sign sequence of Deng, Fu and Kang
\cite[Theorem 4.9]{DFK}. To specify the even labels,
suppose inductively that $P_\tau(I)$ is known for $I\in\mathcal I_n$.
Indeed, each proper prefix is either a string of zeros or has its
last $1$ at a position less than $n$, and $\tau(I)$ is given by
\eqref{eq:sign}. Let $a_I\in\{0,1,\ldots,K-1\}$ be the unique solution of
\begin{equation}\label{eq:congruence}
 P_\tau(I)+2(a_I+1)4^{n-1}\equiv0\pmod K .
\end{equation}
It exists since $K$ is odd. For every $j\geq1$, define
\begin{equation}\label{eq:label}
 \tau(I0^j)=
 \begin{cases}
 2,& j=iB\text{ for some }1\leq i\leq a_I,\ \text{or }j=(K-1+m_n)B,\\
 0,&\text{otherwise}.
 \end{cases}
\end{equation}
Since $K-1+m_n>a_I$, the last occurrence of $2$ in
\eqref{eq:label} is distinct from the first $a_I$ occurrences.
Every finite word containing a $1$ has a unique expression $I0^j$
with $I\in\mathcal I_n$ for some $n$ and $j\geq0$. Hence the
definition is unambiguous. Along the zero continuation of $I0^j$
there are at most $a_I+1\leq K$ further nonzero labels. This proves
regularity and \eqref{eq:bounded} with $L\leq K$.

Put $\LL=\LL(\tau)$ and $\GG=\LL/K$. For $I\in\mathcal I_n$,
\eqref{eq:tree} and \eqref{eq:label} give
\begin{align}
 \lambda_\tau(I)&=A_I+2\cdot4^{N_n},&
 A_I&=P_\tau(I)+2\cdot4^{n-1}\sum_{i=1}^{a_I}D^i,
 \label{eq:lambda}\\
 H_n&=n+(K-1)B,& N_n&=H_n-1+Bm_n.
 \label{eq:positions}
\end{align}
By \eqref{eq:order} and \eqref{eq:congruence},
\[
 \lambda_\tau(I)\equiv P_\tau(I)+2(a_I+1)4^{n-1}\equiv0\pmod K .
\]
All the digits in $A_I$ have absolute value at most $2$ and their
exponents are less than $H_n$. Consequently,
\begin{equation}\label{eq:A}
 |A_I|\leq 2\sum_{j=0}^{H_n-1}4^j<\frac23\,4^{H_n},
 \qquad N_n\geq H_n.
\end{equation}
In particular $\lambda_\tau(I)>0$. We have proved that
$0\in\LL\subset K\N_0$ and $0\in\GG\subset\N_0$.

\subsection{Maximal orthogonality}
For every choice of the positive integers $m_n$, we claim that
\begin{equation}\label{eq:common}
 s\LL\text{ is a spectrum of }\mu_4\quad\text{for every }s\in\OO.
\end{equation}
By Lemma~\ref{lem:common}, it suffices to verify \eqref{eq:periodic}.
Suppose that the labels of an infinite path are eventually periodic
with period $p$. If an odd label occurs in the periodic part, then the
same sign occurs at all sufficiently large indices of some residue class
modulo $p$. But \eqref{eq:sign} gives arbitrarily long blocks on which
every odd label has the opposite sign. Each such block of length at
least $p$ meets that residue class, a contradiction. Thus all labels
are eventually even. The input is then eventually zero, and the
regularity of $\tau$ implies that all labels are eventually zero.
This proves \eqref{eq:common}. For every $s\in\OO$, the spectrum
$s\LL$ is contained in $K\Z$. Lemma~\ref{lem:division} shows that
$s\GG$ is maximal orthogonal, and $Ks\GG=s\LL$ is a spectrum. Thus
\begin{equation}\label{eq:contain}
 \OO\subset\MM(\GG),\qquad K\OO\subset\SSp(\GG).
\end{equation}

\Needspace{13\baselineskip}
To exclude nonintegral dilations we use two specific branches.
\begin{lemma}\label{lem:gcd}
If $m_3=m_2+1$, then $\gcd\LL=K$ and $\gcd\GG=1$.
\end{lemma}
\begin{proof}
Let $g=\gcd\LL$. Since $\lambda_\tau(1)$ is odd, $g$ is odd.
For $n=2,3$, set $I_n=0^{n-1}1$. By \eqref{eq:sign},
$\sigma_2=\sigma_3=-1$. Thus $P_\tau(I_n)=-4^{n-1}$ and
\eqref{eq:congruence} gives $a_{I_n}=(K-1)/2$. Since $g$ is odd, it divides each of the two integers
\[
 u_n:=\frac{\lambda_\tau(I_n)}{4^{n-1}}
 =-1+2\sum_{i=1}^{(K-1)/2}D^i+2D^{K-1+m_n},\qquad n=2,3 .
\]
Taking the difference gives $g\mid 2D^{K-1+m_2}(D-1)$. Since
$\gcd(g,2D)=1$, we obtain $D\equiv1\pmod g$. In particular,
\[
 0\equiv u_2\equiv -1+(K-1)+2=K\pmod g .
\]
On the other hand $K\mid g$ by construction. This proves the lemma.
\end{proof}

Suppose that $m_3=m_2+1$ and $t\in\MM(\GG)$. As $0\in t\GG$,
\eqref{eq:zeros} implies $t\GG\subset\Z$. By Lemma~\ref{lem:gcd},
$1$ is an integral linear combination of finitely many elements of
$\GG$, so $t\in\Z$. If $t$ is even, the frequency $1$ could be adjoined
to $t\GG$ by \eqref{eq:zeros}, contradicting maximality. In view of
\eqref{eq:contain}, this proves
\begin{equation}\label{eq:max}
 \MM(\GG)=\OO .
\end{equation}

\subsection{A uniform estimate for the remaining odd dilates}
Fix $\ell\in\N_0$ and $r\in\OO$ with $K\nmid r$. The zero frequency
contributes $W(4^\ell)=0$ to $Q_{r\GG}(4^\ell)$ by \eqref{eq:zeros}.
Suppose the first $1$ of $I\in\mathcal I_n$ occurs at position $k$.
Comparing $I0^\infty$ with $0^\infty$ gives
$\lambda_\tau(I)\in4^{k-1}\OO$. As $K$ is odd and divides
$\lambda_\tau(I)$, we have $r\lambda_\tau(I)/K\in4^{k-1}\OO$.
For $k\leq\ell$ it follows that
\[
 4^\ell+\frac{r\lambda_\tau(I)}K\in4^{k-1}\OO,
\]
so this term also vanishes. Write $\mathcal I_{n,\ell}$ for the
words in $\mathcal I_n$ beginning with $\ell$ zeros. We obtain
\begin{equation}\label{eq:shell}
 Q_{r\GG}(4^\ell)=
 \sum_{n>\ell}\ \sum_{I\in\mathcal I_{n,\ell}}
 W\left(4^\ell+\frac{r\lambda_\tau(I)}{K}\right),
 \qquad \#\mathcal I_{n,\ell}=2^{n-\ell-1}.
\end{equation}
This identity uses only regularity of the mapping and divisibility
of the frequencies by $K$. In particular it also applies to the
mapping in Section~\ref{sec:dai}.

For the prescribed sequences in Proposition~\ref{prop:quantitative},
put
\[
 \rho=\cos^2\!\left(\frac{\pi}{2K}\right)<1,
 \qquad c_\ell=\lceil\log_4 R_\ell\rceil.
\]
For $n\geq1$, we require
\begin{equation}\label{eq:length}
 Bm_n>c_{n-1},\qquad
 \rho^{Bm_n-c_{n-1}}\leq4^{-n}\eps_{n-1}\qquad(n\geq1).
\end{equation}
Let $b_n$ be the least positive integer satisfying \eqref{eq:length}
in place of $m_n$. Set $m_n=b_n$ for $n\notin\{2,3\}$ and
\[
 m_2=\max\{b_2,b_3-1\},\qquad m_3=m_2+1 .
\]
Then $m_2\geq b_2$ and $m_3\geq b_3$, so \eqref{eq:length} still
holds for every $n$. The relation $m_3=m_2+1$ also ensures
\eqref{eq:max}.

\Needspace{11\baselineskip}
Assume now that $|r|\leq R_\ell$. For $n>\ell$,
$I\in\mathcal I_{n,\ell}$ and $H_n+c_{n-1}\leq j\leq N_n$,
\eqref{eq:lambda} gives
\begin{equation}\label{eq:phase}
 \frac{4^\ell+r\lambda_\tau(I)/K}{4^j}
 =\frac{2r4^{N_n-j}}{K}+\frac{4^\ell+rA_I/K}{4^j}.
\end{equation}
Since $K$ is odd and $K\nmid r$, we have $K\nmid r4^{N_n-j}$ and hence
\[
 \dist\left(\frac{2r4^{N_n-j}}K,2\Z\right)\geq\frac2K .
\]
Moreover, $H_n-\ell\geq1+(K-1)B\geq K$ and
$|r|\leq R_{n-1}\leq4^{c_{n-1}}$. By \eqref{eq:A},
\[
 \left|\frac{4^\ell+rA_I/K}{4^j}\right|
 \leq 4^{-K}+\frac{2}{3K}\leq\frac1K.
\]
Thus the distance of the left-hand side of \eqref{eq:phase} from
$2\Z$ is at least $1/K$. On this range $f$ is bounded above by
$\rho$. There are exactly $Bm_n-c_{n-1}$ such indices $j$ by
\eqref{eq:positions}. All other factors in
\eqref{eq:product} are at most $1$, so \eqref{eq:length} gives
\[
 W\left(4^\ell+\frac{r\lambda_\tau(I)}K\right)
 \leq \rho^{Bm_n-c_{n-1}}\leq4^{-n}\eps_{n-1}.
\]
Using \eqref{eq:shell} and $\eps_{n-1}\leq\eps_\ell$ for $n>\ell$
gives
\[
 \begin{aligned}
 Q_{r\GG}(4^\ell)
 &\leq\sum_{n>\ell}2^{n-\ell-1}4^{-n}\eps_{n-1}\\
 &\leq 4^{-\ell}\eps_\ell\sum_{h=1}^\infty 2^{h-1}4^{-h}
 =\tfrac12\,4^{-\ell}\eps_\ell\leq\eps_\ell.
 \end{aligned}
\]
This proves \eqref{eq:rate} for the same $\GG$ throughout the
prescribed ranges. In particular, for each fixed $r\in\OO$ with
$K\nmid r$, we have $Q_{r\GG}(4^\ell)\to0$, so $r\GG$ cannot be a
spectrum by Lemma~\ref{lem:JP}\textup{(ii)}. Since
$\SSp(\GG)\subset\MM(\GG)$, \eqref{eq:contain} and \eqref{eq:max}
give $\SSp(\GG)=K\OO$, proving Proposition~\ref{prop:quantitative}.\qed

\begin{remark}\label{rem:dai-rate}
In particular, take $K=3$, $\eps_\ell=4^{-\ell}/2048$ and
$R_\ell=4^\ell$. By \eqref{eq:rate} with $r=1$, the spectrum
$\LL=3\GG$ in Corollary~\ref{cor:dai} can be chosen so that
\begin{equation}\label{eq:dai-rate}
 \sum_{\gamma\in\GG}|\muh(4^\ell+\gamma)|^2
 \leq \frac{4^{-\ell}}{2048},\qquad \ell\in\N_0.
\end{equation}
The constant is chosen here for comparison with the explicit
construction below.
\end{remark}

\section{Dai's construction for \texorpdfstring{$b=4$}{b = 4}}\label{sec:dai}

We give a second proof of Corollary~\ref{cor:dai}. The formulas
in \cite[(5.5)--(5.7)]{Dai} yield another spectrum for $\mu_4$
whose quotient by $3$ satisfies the same estimate
\eqref{eq:dai-rate}. The proof of incompleteness requires a
different argument at $b=4$.

In the construction of Section~\ref{sec:main}, take $K=3$, $B=1$,
$m_n=n+5$ and replace \eqref{eq:sign} by $\sigma_n=1$ for all $n$.
Write $\tau_0$ for this mapping and let $\LL_0=\LL(\tau_0)$,
$\GG_0=\LL_0/3$. More explicitly, if $I\in\mathcal I_n$, let $a_I$ be
the unique integer in $\{0,1,2\}$ satisfying
\[
 P_{\tau_0}(I)+2a_I+2\equiv0\pmod3 .
\]
Then $\tau_0(I0^j)=2$ for $1\leq j\leq a_I$ and for $j=n+7$, and
$\tau_0(I0^j)=0$ at all other positive $j$. In particular,
\begin{equation}\label{eq:dai-freq}
 \begin{aligned}
 \lambda_{\tau_0}(I)&=A_I+2\cdot4^{2n+6},\qquad
 0\leq A_I<\tfrac23\,4^{n+2},\\
 A_I&=P_{\tau_0}(I)+2\sum_{i=0}^{a_I-1}4^{n+i}.
 \end{aligned}
\end{equation}
Since \eqref{eq:bounded} holds with $L\leq3$, $\LL_0$ is a spectrum
by Lemma~\ref{lem:common}. Also $\LL_0\subset3\N_0$, so $\GG_0$ is
maximal orthogonal by Lemma~\ref{lem:division}.

In the proof of \cite[Theorem~5.2]{Dai}, the passage from (5.44)
to (5.45) uses $q\leq b-3$ to identify a
block of digits equal to $q$ in the expansion of the divided
frequency. When $(q,b)=(2,4)$, the digit $2$ is the largest allowed
digit in $\{-1,0,1,2\}$, and a carry can change the entire block.
For example, $I=1$ gives $a_I=0$ and
\[
 \frac{\lambda_{\tau_0}(1)}3
 =\frac{1+2\cdot4^8}{3}
 =43+2\sum_{j=3}^7 4^j
 =4^8-\sum_{j=0}^7 4^j.
\]
The largest value of the first three digits is $2(1+4+4^2)=42$.
Thus the remainder $43$ forces a carry through all five digits
equal to $2$. We avoid this issue by estimating the factors in
\eqref{eq:product} directly.

Let $\ell\in\N_0$, $n>\ell$, $I\in\mathcal I_{n,\ell}$ and
$\gamma=\lambda_{\tau_0}(I)/3$. For $n+2\leq j\leq2n+6$,
\eqref{eq:dai-freq} gives
\[
 \frac{4^\ell+\gamma}{4^j}
 =\frac23\,4^{2n+6-j}+\frac{4^\ell+A_I/3}{4^j},
 \qquad
 0\leq\frac{4^\ell+A_I/3}{4^j}
 <\frac1{64}+\frac29<\frac13.
\]
Since $4^k\equiv1\pmod3$ for $k\geq0$, the first term is congruent
to $2/3$ modulo $2$. The full expression therefore lies in $[2/3,1)$
modulo $2$. Each of the $n+5$ corresponding factors in \eqref{eq:product}
is at most $\cos^2(\pi/3)=1/4$. Using \eqref{eq:shell} with $r=1$
and $K=3$ gives
\[
 Q_{\GG_0}(4^\ell)\leq\sum_{n=\ell+1}^\infty
 2^{n-\ell-1}4^{-(n+5)}=\frac{4^{-\ell}}{2048}.
\]
Lemma~\ref{lem:dim} yields $\dim H_{\GG_0}^\perp=\infty$.
Thus $\GG_0$ is incomplete, as required.

\begin{remark}
The two choices of odd labels lead to different dilation properties.
In Section~\ref{sec:main}, $3\LL$ is a spectrum by \eqref{eq:common}.
Here $3\LL_0=\{3\lambda:\lambda\in\LL_0\}$ fails even to be maximal
orthogonal. Indeed, for $\lambda\in\LL_0$ let $k$ be the position
of the first zero in its eventually zero input. The first $k-1$
labels are $1$ and the $k$th label is even. Thus
\[
 1+3\lambda\equiv 1+3\sum_{j=0}^{k-2}4^j
 =4^{k-1}\pmod {2\cdot4^{k-1}}.
\]
The sum is empty when $k=1$. It follows that
$1+3\lambda\in4^{k-1}\OO$ for every $\lambda\in\LL_0$.
Multiplication by $3$ preserves orthogonality by \eqref{eq:zeros}.
Since $3\LL_0\subset\N_0$, the frequency $-1$ is new and the
congruence shows that it can be adjoined to $3\LL_0$. This explains the role of
the alternating signs in \eqref{eq:sign} when all odd dilates are
considered simultaneously.
\end{remark}

\Needspace{16\baselineskip}


\begin{thebibliography}{99}
\bibitem{Dai12}
\textsc{X.-R. Dai}, \emph{When does a Bernoulli convolution admit a spectrum?}
Adv. Math. \textbf{231} (2012), 1681--1693.

\bibitem{Dai}
\textsc{X.-R. Dai}, \emph{Spectra of Cantor measures}, Math. Ann.
\textbf{366} (2016), 1621--1647. Preprint version available at
\href{https://arxiv.org/abs/1401.4630}{\mbox{arXiv:1401.4630}}.

\bibitem{DFH}
\textsc{X.-R. Dai, Y.-S. Fu and X.-G. He},
\href{https://doi.org/10.1360/SSM-2025-0083}{\emph{The theory of one-dimensional
spectral measures}}
(in Chinese), Sci. Sin. Math. \textbf{56} (2026), 1577--1602.

\bibitem{DHL}
\textsc{X.-R. Dai, X.-G. He and C.-K. Lai}, \emph{Spectral property of Cantor
measures with consecutive digits}, Adv. Math. \textbf{242} (2013), 187--208.

\bibitem{DHLau14}
\textsc{X.-R. Dai, X.-G. He and K.-S. Lau}, \emph{On spectral $N$-Bernoulli
measures}, Adv. Math. \textbf{259} (2014), 511--531.

\bibitem{DFK}
\textsc{G. Deng, Y.-S. Fu and Q. Kang}, \emph{Spectral eigen-subspace and tree
structure for a Cantor measure}, preprint (2024),
\href{https://arxiv.org/abs/2407.13075}{\mbox{arXiv:2407.13075}}.

\bibitem{DHS}
\textsc{D.~E.~Dutkay, D.~Han and Q.~Sun}, \emph{On the spectra of a Cantor measure},
Adv. Math. \textbf{221} (2009), 251--276.

\bibitem{DJ07}
\textsc{D.~E.~Dutkay and P.~E.~T.~Jorgensen}, \emph{Analysis of orthogonality and of
orbits in affine iterated function systems}, Math. Z. \textbf{256} (2007), 801--823.

\bibitem{HTW}
\textsc{X.-G. He, M.-W. Tang and Z.-Y. Wu}, \emph{Spectral structure and spectral
eigenvalue problems of a class of self-similar spectral measures}, J. Funct. Anal.
\textbf{277} (2019), 3688--3722.

\bibitem{HL08}
\textsc{T.-Y. Hu and K.-S. Lau}, \emph{Spectral property of the Bernoulli
convolutions}, Adv. Math. \textbf{219} (2008), 554--567.

\bibitem{JP}
\textsc{P.~E.~T.~Jorgensen and S. Pedersen}, \emph{Dense analytic subspaces in
fractal $L^2$-spaces}, J. Anal. Math. \textbf{75} (1998), 185--228.

\bibitem{Lu}
\textsc{Z.-Y. Lu}, \emph{The spectral eigenvalue set and Beurling dimension on self-similar measures},
J. Math. Pures Appl. \textbf{205} (2026), Paper No. 103809.

\bibitem{WangWu}
\textsc{C. Wang and Z.-Y. Wu}, \emph{On spectral eigenvalue problem of a class of
self-similar spectral measures with consecutive digits}, J. Fourier Anal. Appl.
\textbf{26} (2020), Paper No. 82.


\bibitem{WZ}
\textsc{Z.-Y. Wu and M. Zhu}, \emph{Scaling of spectra of self-similar measures with consecutive digits},
J. Math. Anal. Appl. \textbf{459} (2018), 307--319.

\end{thebibliography}
\end{document}